\documentclass[11pt]{amsproc} 
\usepackage{latexsym,fancyhdr}   
\usepackage{amsmath,amssymb,xcolor} 
\usepackage{multicol}   
\usepackage{mathtools}

\usepackage{caption} 
\usepackage{mathabx} 
\usepackage{needspace}  
\usepackage{hyperref}
\usepackage{multirow}

\usepackage{ifthen,url,cite}
\usepackage[foot]{amsaddr}
\usepackage{libertine} 
\usepackage{longtable} 
\usepackage{upquote}  
\usepackage{listings}
\usepackage{textcomp} 
\usepackage{adjustbox}  
 
 \usepackage[a4paper,right=2.6cm, left=2.6cm, top=3.2cm, bottom=3.2cm, marginpar=1.6cm]{geometry}

\usepackage{environ}
 \usepackage{fancyvrb,fbox}

\newcommand{\mydot}{\noindent\textcolor{black}{\large$\blacktriangleright$}\hspace{0.5em}}

\usepackage{bm}
\usepackage{bbm}

\usepackage{algorithm}
\usepackage{algpseudocode}
\algnewcommand{\algorithmicand}{\textbf{ and }}

\algnewcommand{\IfThen}[2]{\State \algorithmicif\ #1\ \algorithmicthen\ #2\ \algorithmicend\ \algorithmicif}

\newtheorem{Tma}{Theorem}[section]

\newtheorem{lemma}[Tma]{Lemma}

\newtheorem{proposition}[Tma]{Proposition}

\newtheorem{theorem}[Tma]{Theorem}
\theoremstyle{definition}
\newtheorem{definition}[Tma]{Definition}

\newtheorem{remark}[Tma]{Remark}

\newcommand{\Aut}{{{\text{\rm{Aut}}}}}
\newcommand{\Inn}{{{\text{\rm{Inn}}}}}

\newcommand{\Out}{{{\text{\rm{Out}}}}}

\newcommand{\can}{{\rm can}}

\newcommand{\httpsurl}[1]{\href{https://#1}{\nolinkurl{#1}}}

\newcommand{\rev}[1]{#1}

\newcounter{ithmcount}
\newenvironment{iprf}{\begin{list}{{\rm
    \alph{ithmcount})}}{\usecounter{ithmcount}\labelwidth-5pt
      \leftmargin0pt \topsep3pt \itemsep1pt \parsep2pt}}{\end{list}}

\newenvironment{ithm}{\begin{list}{{\rm \alph{ithmcount})}}{\usecounter{ithmcount}\labelwidth18pt
      \leftmargin18
pt \topsep3pt \itemsep1pt \parsep2pt}}{\end{list}}

\newenvironment{items}{
\begin{list}{$\alph{item})$}
{\labelwidth18pt \leftmargin20pt \topsep3pt \itemsep5pt \parsep0pt}}
{\end{list}}

\usepackage[T1]{fontenc} 
\usepackage{xurl} 
\usepackage{booktabs}
\newcommand{\SL}{\operatorname{SL}}
\newcommand{\PSL}{\operatorname{PSL}}
\newcommand{\PGL}{\operatorname{PGL}}
\newcommand{\GL}{\operatorname{GL}}
 
\title{Supplement flags and isomorphisms of non-solvable groups}

\author{Claude Archer}
\author{Heiko Dietrich}
\address{Brussels, Belgium; Monash University, School of Mathematics, Clayton, VIC, Australia}
\email{claudearcher@yahoo.fr; heiko.dietrich@monash.edu}

\thanks{Part of this research is based on the PhD thesis \cite{thesis} of the first author. The second author was supported by a Universities Australia Grant in the Australia-Germany Joint Research Cooperation Scheme (\emph{The SmallGroups Library: New Classifications via Symbolic Computation}).}

\renewcommand{\leq}{\leqslant}

\begin{document} 

\vspace*{1cm}

\begin{abstract}
  Every finite non-solvable group $G$ decomposes as $G = PS$ where $P = G^{(\infty)}$ is the perfect residuum and $S$ is a solvable subgroup. We study how isomorphisms interact with these decompositions with the aim of reducing isomorphism testing of non-solvable groups to that of their solvable supplements. Here we focus on a class $\mathcal{P}$ of perfect groups that contains $\PSL_2(p)$ and $\SL_2(p)$ for all primes $p>3$. For $G$ with $P\in\mathcal{P}$ we introduce the \emph{supplement flag} of $G$: this is a solvable supplement $S$ of order  $|Z(P)|\cdot|G/P|$ together with its normal subgroups $C_G(P)$ and $Z(P)$. We prove that, for fixed $P$, the isomorphism types of such groups $G$ correspond to the isomorphism types of supplement flags satisfying simple order conditions; this reduces non-constructive isomorphism testing and canonical labelling to identifying $P$ and to computations with solvable groups. For this purpose we also present a new algorithm that \rev{identifies the perfect groups of order at most $2\cdot 10^6$, which are provided by GAP's perfect group library  (Holt \& Plesken 1989; Hulpke 2022).}  These methods apply to more than $99.90\%$ of the isomorphism types of non-solvable groups of order less than $23{,}040$ (Archer 2002). Our algorithms are implemented in the GAP package {\footnotesize\texttt{NonsolvGrpIso}}. In our examples, this implementation is two to three orders of magnitude faster than GAP's generic isomorphism test, and in some cases considerably faster than {\sc Magma}'s implementation of the algorithm of Cannon \& Holt (2003).  
\end{abstract}  
 
\maketitle

\section{Introduction}
\label{sec_intro}
All groups in this work are finite. The \emph{Group Isomorphism Problem} is the decision problem that asks whether two given groups are isomorphic; the \emph{constructive} version also asks for an explicit isomorphism if the groups are isomorphic. In general, these are challenging problems, both in theory and in practice, and their difficulty heavily depends on the input format and the properties of the groups; we refer to  the Handbook of Computational Group Theory \cite{HoltEick} for more background information.

For  non-solvable groups, the isomorphism problem remains an active area of research, and general isomorphism algorithms such as the ones of Cannon \& Holt \cite{cannon} and Holt \& Rees \cite{Rees} often have practical limitations; we outline several challenges in Section \ref{sec_issues}. By contrast, for solvable groups given by polycyclic presentations there are efficient specialised algorithms, see \cite[Sections 8.9 and~9.4.5]{HoltEick} and the work of Barrera Acevedo et al.\ \cite{BADH} and O'Brien \cite{Obrien93}. The aim of the present work is to develop a new isomorphism test for non-solvable groups $G$ whose perfect residuum lies in a certain class of perfect groups (Definition \ref{def_classP}), based on Archer's supplement method \cite{thesis} (see also \cite[p.~403]{HoltEick}). Our approach reduces the problem to identifying the perfect residuum $P$ and to computations with a solvable group of order $|Z(P)|\cdot|G/P|$. This test is applicable to more than $99.99\%$ of the approximately $4.8$ billion non-solvable groups of order $\leq 30{,}720$ counted on Horn's website \cite{HornCounts}.

A well-established computational framework for non-solvable 
groups is the 
 \emph{solvable radical paradigm}, see \cite[Chapter 10 and Section 2.3.5]{HoltEick},
 which  works with the largest solvable normal subgroup $R$ of a group 
 $G$ (the solvable radical) and its Fitting-free quotient $G/R$. This structure 
 underpins the algorithm in \cite{cannon}. 
 Our approach takes the opposite point of view and  is  based on Archer's  supplement method \cite{thesis}, which constructs non-solvable groups from the existing classifications of perfect groups (Holt \& Plesken \cite{HoltPlesken}, Hulpke~\cite{hulpke}) and of solvable groups (Besche, Eick \& O'Brien \cite{besche}).
If $G$ is a non-solvable group, 
 then its derived series
 terminates in the  nontrivial \emph{perfect residuum} 
 $P=G^{(\infty)}$ of $G$, and so $G$ is an extension of the solvable 
 group $G/P$ by $P$. Instead of working with $R$ and $G/R$, we work with $P$ and a solvable supplement to $P$ in $G$: for the groups considered here, $P$ only needs to be identified up to isomorphism, and all remaining computations take place in a solvable group, where effective algorithms are often available. As demonstrated below, this makes our approach practical. We now describe our main results and then comment on the significance.

\subsection{Main results and structure of this work}\label{sec_main}
In Section~\ref{sec_structure}, we describe non-solvable groups in terms of their perfect residuum and a solvable supplement, and we explain how isomorphisms act on these decompositions, see Propositions~\ref{prop_isopair} and~\ref{prop_isosupp}; these results form the foundation of our further investigations. From Section \ref{sec_classP} onwards we focus on groups in the class $\mathcal{G}$ which is defined as follows.

\begin{definition}\label{def_classP}
  \begin{ithm}
 \item An \emph{outer involution} of a group $P$ is an involution in $\Aut(P)\setminus\Inn(P)$.
 \item Let $\mathcal{P}$ be the class of nontrivial perfect groups $P$ such that  $\Aut(P)=\langle \Inn(P),t \rangle$ for some outer involution $t$ or $t=1$,  all outer involutions of $P$ are $\Inn(P)$-conjugate, and  $|Z(P)|\leq 2$.
 \item  Let $\mathcal{G}$ be the class of non-solvable groups with perfect residuum in $\mathcal{P}$.
  \end{ithm}
\end{definition}

We observe in Proposition \ref{prop_linear}  that $\mathcal{P}$ contains  $\PSL_2(p)$ and $\SL_2(p)$ for all primes $p>3$,  and indicate in Section \ref{sec_largeclass} why it is expected that the class $\mathcal{G}$ covers the vast majority of non-solvable groups of any bounded order. The main contributions of our work can be summarised as follows.
\begin{items}
\item[(A)] A reduction of the isomorphism problem: For $G\in\mathcal{G}$ with perfect residuum $P$, we introduce its \emph{supplement flag} $(S,C,Z)$: the group $S$ is a solvable supplement to $P$ in $G$ of order $|Z(P)|\cdot|G/P|$, and $C=C_G(P)$ and $Z=Z(P)$ are normal subgroups of $S$. We prove that the isomorphism type of $G$ is determined by those of $P$ and of its supplement flag, see  Theorem~\ref{thm_main}. Moreover, we show that for a fixed $P\in\mathcal{P}$, the isomorphism types of groups with perfect residuum $P$ correspond to the isomorphism types of certain supplement flags, see Theorem~\ref{thm_class}. 
\item[(B)] Identification of perfect groups: A theorem of Herzog \cite{Herzog} implies  that among perfect groups, $\PSL_2(p)$ and $\SL_2(p)$ for primes $p>3$ are determined by their order, see Proposition~\ref{prop_herzog}. For fast identification of other perfect groups, in Section \ref{sec_perfectid} we introduce a new algorithm that applies \rev{to all  orders less than $2\cdot 10^6$; see Remark \ref{rem_notcovered} for a comment on runtimes.}
\item[(C)] Isomorphism tests: Based on (A) and (B), we describe an effective non-constructive isomorphism test for groups in $\mathcal{G}$ that does not require constructing an explicit isomorphism between the perfect residua; see Algorithm~\ref{alg_test} and Proposition~\ref{prop_alg}.  We also introduce a canonical labelling for groups in $\mathcal{G}$ that extends the canonical labellings for finite solvable groups in \cite{BADH}; see Theorem~\ref{thm_label}. The isomorphism test and canonical labelling both reduce the problem of deciding isomorphism between non-solvable groups to identifying perfect residua and constructing isomorphisms between supplement flags. A constructive version of our test is described in Lemma~\ref{lem_constr}; this also requires explicit isomorphisms between the perfect residua. The practicality of our test depends on that of the computations with the supplement flags, that is, computations with solvable groups.
\item[(D)] Implementations: Our algorithms are implemented for the computer algebra system GAP \cite{gap} via the package {\small\tt NonsolvGrpIso} \cite{package}; we discuss examples and runtimes in Section \ref{sec_experiments}, including a comparison with GAP's generic isomorphism test and with {\sc Magma}'s \cite{magma} implementation of \cite{cannon}.
\end{items}  

The structural results in Section~\ref{sec_classP} are complementary to the classical cohomological description of extensions with non-abelian
 kernel, see Remark~\ref{rem_cohom}, and build on work that was first developed in the first author's thesis \cite{thesis}. Non-solvable groups outside the class $\mathcal{G}$ will be considered in a sequel \cite{partII}. 

\pagebreak

\subsection{Relevance of our results}\label{sec_bottlenecks}
We illustrate why our results address important problems.

\subsubsection{\bf Challenges for non-solvable group classifications.}\label{sec_issues} Classifying the groups of a given order (or groups with a prescribed property) is an active area of research in group theory. Such a classification usually proceeds in two steps. The first step is to construct a \emph{complete} list such that every group of interest is isomorphic to some group in it. The second, usually harder step is to make this list irredundant, that is, to remove isomorphic duplicates; this is where an effective isomorphism test is required. We illustrate this with the classification of perfect groups and their extensions.

\mydot The \emph{perfect groups} of order at most $10^6$ were classified by Holt \& Plesken \cite{HoltPlesken}. Hulpke's extension \cite{hulpke} to orders between  $10^6$ and $2\cdot 10^6$ required several weeks of CPU time, with more than $90\%$ of that time spent on classifying the  $7{,}344$ perfect groups of
order $1{,}966{,}080$. More than $90\%$ of these $7{,}344$ groups  can be constructed as a central extension of a known perfect group $P$  of order $983{,}040$ by a group  of order $2$. For each of these $P$, its extensions are parametrised up to equivalence by certain group cohomology classes, and reducing these up to isomorphism constituted a major challenge in the classification. Fast identification of perfect groups is also a key step in our isomorphism test.

\mydot A standard construction for \emph{non-solvable groups} is to start with a perfect group and iteratively construct extensions with cyclic groups; the command {\small\texttt{UpwardsExtensions}} of the GAP  package {\small\texttt{GrpConst}} \cite{grpconst} provides this functionality. When run on $P=\SL_2(5)$ to construct all extensions of order $32|P|=3840$ (on an Apple M4 with a memory limit of $30$GB), it computed all extensions of order $3840$ within about $7$mins, but then exceeded the memory limit after about $20$mins of reducing them up to isomorphism. This shows that while iterative cyclic extensions can quickly generate groups, the isomorphism reduction  becomes impractical for larger orders. We reconsider these groups of order $3840$ in Section \ref{sec_3840new}. An alternative construction algorithm for non-solvable groups is presented in \cite{thesis}; see \cite[Section 2.3.2]{EHH} for additional comments.

\subsubsection{\bf The class  $\mathcal{G}$}\label{sec_largeclass}
Since $\PSL_2(5)\cong A_5$ and $\SL_2(5)$ are the two smallest nontrivial perfect groups, groups with these perfect residua have the largest solvable quotients among groups of bounded order. For orders $60\cdot 2^k$, these quotients are $2$-groups, and Table~\ref{tab_counts} in the Appendix shows that these extensions dominate the non-solvable groups of such orders. This is not only because there are \emph{many} $2$-groups, but also because each $2$-group gives rise to \emph{many} extensions on average: Archer's thesis \cite{thesis} showed
that even a small number of $2$-groups can produce millions of non-isomorphic non-solvable groups when they occur as solvable quotients in extensions by $\SL_2(5)$. For example, the $2{,}328$ groups of order $128$ yield $7{,}194{,}454$ groups with perfect residuum $\SL_2(5)$, about $3{,}090$ per $2$-group, and the $56{,}092$ groups of order $256$ yield about $4.3$ billion, about $77{,}107$ per $2$-group. Table~\ref{tab_counts} is therefore in line with the  conjecture that almost all finite groups are $2$-groups (e.g., more than $99\%$ of the groups of order at most $2{,}000$ have order $2^{10}$) and suggests an analogue for non-solvable groups: as $n\to\infty$, the proportion of non-solvable groups of order at most $n$ with perfect residuum $\PSL_2(5)$ or $\SL_2(5)$ might tend to~$1$, in which case almost all non-solvable groups would lie in~$\mathcal{G}$. Beyond  the orders of the form $60\cdot 2^k$, Table~\ref{tab_extension_counts} in the Appendix shows that more than $99.90\%$ of the  $8{,}626{,}860$ non-solvable groups of order less than $23{,}040$ lie in $\mathcal{G}$, and most of them  have perfect residuum $\PSL_2(p)$ or $\SL_2(p)$ for a prime $5\leq p\leq 31$. The group counts on \cite{HornCounts} show that  more than $99.99\%$ of the approximately $4.8$ billion non-solvable groups of order $\leq 30{,}720$  lie in~$\mathcal{G}$.

\section{A decomposition of non-solvable groups}\label{sec_structure}
Throughout, we use the following notation.\enlargethispage{0.8cm}

\noindent {\bf Notation.} $G$ is a non-solvable group with perfect residuum $P=G^{(\infty)}$. We write $C=C_G(P)$ for the centraliser of $P$ in $G$ and $Z=Z(P)$ for the centre of $P$. We denote by  $\phi\colon G\to\Aut(P)$ the homomorphism induced by the conjugation action of $G$ on $P$: if $g\in G$, then $\phi(g)$ maps $p\in P$ to $p^g=g^{-1}pg$. Since we write group actions from the right, the composition $\phi(g)\phi(h)$ is read from left to right. In general, we write $\alpha\beta$ for a composition of maps that is read from left to right, and $\alpha\circ\beta$ for a composition read from right to left. If we consider non-solvable groups $G_1,\ldots,G_\ell$, then we denote the corresponding subgroups and homomorphisms of $G_i$ by $P_i$, $C_i$, $Z_i$, and $\phi_i$, respectively.

\subsection{Solvable supplements}
We first show that $G=PS$ for a solvable subgroup $S\leq G$. We start with some easy observations.

\begin{lemma}\label{lem_basic} The following hold. 
\begin{ithm}
\item We have $\phi(P)=\Inn(P)$ and $P\cap C=Z$, and $\phi$ induces an embedding $G/PC\to\Out(P)$.
\item The quotient $C/Z$ embeds into $G/P$; in particular, $C$ is solvable.
\item If $\psi\colon G_1\to G_2$ is an isomorphism, then  $\psi\circ \phi_1(g)\circ \psi^{-1}=\phi_2(\psi(g))$ for all $g\in G_1$; moreover, $\psi(P_1)=P_2$, $\psi(C_1)=C_2$, $\psi(Z_1)=Z_2$.
\end{ithm}
\end{lemma}
\begin{proof}Parts a) and c) follow by construction;  note that $\phi^{-1}(\Inn(P))=PC$. For part b), the  isomorphism theorem and a) show that  $C/Z=C/(C\cap P)\cong CP/P\leq G/P$; since $Z$ is abelian and $G/P$ is solvable, $C$ is solvable.
\end{proof}

A \emph{supplement} to $P$ in $G$ is a subgroup $S\leq G$ with $G=PS$; since $P$ is normal, $PS=SP$. If $S$ is such a supplement, then  $U=S\cap P$ is normal in $S$, and the  isomorphism theorem shows that $G/P=PS/P\cong S/U$. Thus, $S$ is solvable if and only if $U$ is solvable. The next result shows that we can always arrange this.\enlargethispage{2\baselineskip}

\begin{proposition}\label{prop_nilp} 
 Let $G$ be a non-solvable group with perfect residuum $P$.
\begin{ithm}  
\item There is a solvable supplement $S$ to $P$ in $G$ such that $S\cap P$ is nilpotent.
\item If $A\leq \Aut(P)$ is a supplement to $\Inn(P)$, then $S=\{g\in G\mid \phi(g)\in A\}$ is a supplement to $P$ in $G$ that contains $C$. If $A\cap \Inn(P)=1$, then $S$ is solvable, $S\cap P=Z$ is nilpotent, and  $|S|=|Z|\cdot|G/P|$.
\end{ithm}
\end{proposition}
\begin{proof}
 \begin{iprf} 
 \item Let $S$ be a supplement to $P$ in $G$ of minimal order, and let $U=S\cap P$. If $M<S$ is a maximal subgroup with $U\not\leq M$, then $S=UM$ since $U$ is normal in $S$, and so $G=PS=PM$, contradicting the minimality of $S$. Thus, $U$ lies in the Frattini subgroup of $S$, which is nilpotent by \cite[(5.2.15)]{rob}. In particular, $U$ and $S/U\cong G/P$ are solvable, and so is $S$.
 \item Clearly, $C\leq S$. If $g\in G$, then $\phi(g)=\phi(p)\alpha$ for some $p\in P$ and $\alpha\in A$, so $\phi(p^{-1}g)=\alpha$. Thus, $p^{-1}g\in S$ by definition, which implies $G=PS$, so $S$ is a supplement to $P$ in $G$. Lastly, suppose $A\cap \Inn(P)=1$. If $g\in S\cap P$, then $\phi(g)\in A\cap \Inn(P)=1$, and so $S\cap P\leq P\cap \ker\phi=P\cap C=Z$; clearly, $Z\leq C\leq S$, which proves that  $U=S\cap P=Z$ is abelian. Since $S/U$ and $U$ are solvable, so is $S$. The last claim follows from $G/P\cong S/U=S/Z$.\qedhere
 \end{iprf}
\end{proof}

Motivated by part b), we make the following definition.

\begin{definition}\label{def_preimage}
Let $A\leq \Aut(P)$ be a supplement to $\Inn(P)$. The \emph{preimage supplement} to $P$ in $G$ defined by $A$ is $\phi^{-1}(A)=\{g\in G\mid \phi(g)\in A\}$.
\end{definition}

We conclude this section with a description of $G$ as a quotient of a split extension of a supplement $S$ by $P$. For this we denote by $S\ltimes_\phi P$ the group with underlying set $S\times P$ and multiplication $(s,p)(t,q)=(st,p^{\phi(t)}q)=(st,t^{-1}ptq)$. The next result follows from a short calculation.

\begin{proposition}\label{prop_decomp}
  Let $G$ be a non-solvable group with perfect residuum $P$. If $S$ is a supplement to $P$ in $G$ and $U=S\cap P$, then
  \[S\ltimes_\phi P\to G,\quad (s,p)\mapsto sp,\] 
  is an epimorphism with kernel $\{(u,u^{-1})\mid u\in U\}$ isomorphic to $U$.
\end{proposition}

For $G$ in our class  $\mathcal{G}$, we see in Lemma~\ref{lem_S} below that the group $U=S\cap P$ is central in $P$ and of order at most~$2$. In this case we call the group $(S\ltimes_\phi P)/\{(u,u^{-1})\mid u\in U\}\cong G$ of Proposition \ref{prop_decomp} a \emph{semi-central product} of $S$ and $P$.

\subsection{Isomorphisms and supplements}\label{sec_isosuppl}
We now show how isomorphisms act on supplements. Throughout this section, for $i\in\{1,2\}$ let $S_i$ be a supplement to $P_i$ in $G_i$, and let $U_i=S_i\cap P_i$. 

\begin{proposition}\label{prop_isopair}
Let $\pi\colon P_1\to P_2$ and $\sigma\colon S_1\to S_2$ be isomorphisms. There is an isomorphism $\psi\colon G_1\to G_2$ with $\psi|_{P_1}=\pi$ and $\psi|_{S_1}=\sigma$ if and only if
\begin{align}
\sigma(U_1)&=U_2,\tag{i}\label{eq_iso1}\\
\sigma(u)&=\pi(u)\quad\text{for all $u\in U_1$, and}\tag{ii}\label{eq_iso2}\\
\phi_2(\sigma(s))&=\pi\circ\phi_1(s)\circ \pi^{-1}\quad\text{for all $s\in S_1$.}\tag{iii}\label{eq_iso3}
\end{align}
In this case, $\psi(sp)=\sigma(s)\pi(p)$ for all $s\in S_1$ and $p\in P_1$.
\end{proposition}
\begin{proof}
  If $\psi$ exists with $\psi|_{P_1}=\pi$, $\psi|_{S_1}=\sigma$, then \eqref{eq_iso1}, \eqref{eq_iso2}, \eqref{eq_iso3} follow from Lemma~\ref{lem_basic}c). Conversely, suppose $\pi$ and $\sigma$ satisfy \eqref{eq_iso1}, \eqref{eq_iso2}, \eqref{eq_iso3}. Let $\psi\colon G_1\to G_2$ be defined by $\psi(sp)=\sigma(s)\pi(p)$; recall that $G_i=S_iP_i=P_iS_i$. This is well-defined: if $sp=tq$ with $p,q\in P_1$ and $s,t\in S_1$, then $u=t^{-1}s=qp^{-1}\in U_1$, and \eqref{eq_iso2} yields $\psi(sp)=\sigma(s)\pi(p)=\sigma(t)\sigma(u)\pi(p)=\sigma(t)\pi(u)\pi(p)=\psi(tq)$. It is surjective since $G_2=S_2P_2$. If $s,t\in S_1$ and $p,q\in P_1$, then $sp\cdot tq=st\cdot p^tq$, and \eqref{eq_iso3} yields $\pi(p)^{\sigma(t)}=\pi(p^t)$. Thus, $\psi$ is a homomorphism:
\[\psi(sp)\psi(tq)=\sigma(s)\sigma(t) \pi(p)^{\sigma(t)}\pi(q)=\sigma(st)\pi(p^tq)=\psi(st\cdot p^tq)=\psi(sp\cdot tq).\]
Lastly, $|G_i|=|P_i||S_i|/|U_i|$ and \eqref{eq_iso1} show that $|G_1|=|G_2|$, so $\psi$ is an isomorphism.
\end{proof}
 
\begin{remark}We note that \eqref{eq_iso1} is not implied by \eqref{eq_iso2} and \eqref{eq_iso3}. For example, consider $G_1=\SL_2(5)\times C_2$ and $G_2=\SL_2(5)$ with $S_1=1\times C_2$ and $S_2=Z(G_2)$, so $U_1=1$ and $U_2=S_2$. If $\pi$ is the natural isomorphism $P_1=\SL_2(5)\times 1\to P_2$ and $\sigma$ is the unique isomorphism $S_1\to S_2$, then \eqref{eq_iso2} and \eqref{eq_iso3} hold and $\psi(sp)=\sigma(s)\pi(p)$ defines an epimorphism $G_1\to G_2$, but not an isomorphism.
\end{remark}

The next proposition shows that the search for isomorphisms can be reduced to preimage supplements.

\begin{proposition}\label{prop_isosupp} 
Let $\pi'\colon P_1\to P_2$ be an isomorphism, let $A_2\leq\Aut(P_2)$ with $\Aut(P_2)=\Inn(P_2)A_2$, and let $A_1=\pi'^{-1}\circ A_2\circ \pi'$. For $i\in\{1,2\}$ let $S_i=\phi_i^{-1}(A_i)$ be the preimage supplement defined by $A_i$. Then $G_1\cong G_2$ if and only if there are $\beta\in A_2$ and an isomorphism $\sigma\colon S_1\to S_2$ such that $\pi=\beta\circ \pi'$ and $\sigma$ satisfy \eqref{eq_iso1}, \eqref{eq_iso2}, \eqref{eq_iso3}.
\end{proposition}
\begin{proof}
  One direction follows directly from Proposition~\ref{prop_isopair}. Conversely, let $\psi\colon G_1\to G_2$ be an isomorphism. Then $\psi|_{P_1}\circ \pi'^{-1}$ is an automorphism of $P_2$, and since $\Aut(P_2)=\Inn(P_2)A_2$, there are $\beta\in A_2$ and $x\in P_2$ such that $\psi|_{P_1}\circ \pi'^{-1}=\phi_2(x)\circ\beta$. Define $\pi=\beta\circ\pi'$, so $\psi|_{P_1}=\phi_2(x)\circ\pi$, that is, $\psi(p)=x^{-1}\pi(p)x$ for all $p\in P_1$.  Replacing $\psi$ by the isomorphism $g\mapsto x\psi(g)x^{-1}$, we can assume that $\psi|_{P_1}=\pi$. Now Lemma~\ref{lem_basic}c) shows that $\phi_2(\psi(g))=\pi\circ\phi_1(g)\circ\pi^{-1}=\beta\circ \pi'\circ\phi_1(g)\circ \pi'^{-1}\circ\beta^{-1}$ for all $g\in G_1$. Since $\beta\in A_2$, this lies in $A_2$ if and only if $\phi_1(g)\in A_1$. By the definition of preimage supplements,  $\psi(S_1)=S_2$, and now the claim follows from Proposition~\ref{prop_isopair} with $\sigma=\psi|_{S_1}$.
\end{proof}

Proposition \ref{prop_isosupp} requires us to start with a fixed isomorphism $\pi'\colon P_1\to P_2$. In the next section we show that this is not necessary if we assume that $P_1,P_2$ are in the class $\mathcal{P}$: in this case, suitable supplements can be computed directly, and this is the basis of our fast isomorphism test in Section~\ref{sec_test}.

\section{The class $\mathcal{G}$}\label{sec_classP}
From now on, we focus on non-solvable groups in the class $\mathcal{G}$, that is, groups whose perfect residuum lies in $\mathcal{P}$, see Definition \ref{def_classP}. Every nontrivial perfect group $P$ with $|Z(P)|\leq 2$ and $\Out(P)=1$ lies in $\mathcal{P}$. For such $P$, every group $G$ with perfect residuum $P$ satisfies  $G=PC_G(P)$; see Lemma \ref{lem_basic}a). The next result shows that $\mathcal{P}$ contains the groups $\PSL_2(p)$ and $\SL_2(p)$ for primes $p>3$.

\begin{proposition}\label{prop_linear}
For every prime $p>3$, the groups $\PSL_2(p)$ and $\SL_2(p)$ lie in $\mathcal{P}$.
\end{proposition}
\begin{proof}
  Let $P$ be one of these groups; it is well known that $P$ is perfect and $|Z(P)|\leq 2$. Moreover, it follows from  \cite[Section~3.3.4 and Theorem~3.2]{Wilson} that $\Aut(\PSL_2(p))\cong \PGL_2(p)$.

Consider the natural map  $\beta\colon \Aut(\SL_2(p))\to\Aut(\PSL_2(p))$. If $\delta$ is an element in the kernel of $\beta$, then $g\mapsto g^{-1}\delta(g)$ is a homomorphism  $\SL_2(p)\to Z(\SL_2(p))$. Since $\SL_2(p)$ is perfect, any such homomorphism is trivial, hence $\delta$ is the identity, and so $\beta$ is injective. It is surjective since conjugation by $\GL_2(p)$ induces all of $\PGL_2(p)$. Thus, $\Aut(P)\cong \PGL_2(p)$ with $\Inn(P)\cong\PSL_2(p)$. We now identify $\Aut(P)=\PGL_2(p)$ and $\Inn(P)=\PSL_2(p)$; note that $[\Aut(P):\Inn(P)]=2$. 

Let $K=Z(\GL_2(p))$ and  fix a non-square $\nu\in\mathbb{F}_p$. The matrix  $a_0=\left(\begin{smallmatrix}0&-\nu\\1&0\end{smallmatrix}\right)$ satisfies $a_0^2\in K$ and $\det(a_0)=\nu$, so the coset $t=a_0K$ is an outer involution and $\Aut(P)=\langle \Inn(P),  t\rangle$. If $aK$ is any outer involution, then $\det(a)$ is a non-square, $a^2=\mu I$ is scalar, and $a$ is non-scalar. Thus the minimal polynomial of $a$ is its characteristic polynomial ${\tt x}^2-{\rm tr}(a){\tt x}+\det(a)$, and since $a^2=\mu I$ we have ${\rm tr}(a)=0$. Since $\det(a)/\nu$ is a square, we can rescale $a$ so that $\det(a)=\nu$. Now $a$ and $a_0$ are non-scalar matrices with the same characteristic polynomial ${\tt x}^2+\nu$, hence they are conjugate in $\GL_2(p)$. This shows that all outer involutions are conjugate in $\Aut(P)$. Note that $\Aut(P)=C_{\Aut(P)}(aK)\Inn(P)$, which shows that the $\Aut(P)$-class of $aK$ coincides with its $\Inn(P)$-class.
\end{proof}

Besides $\SL_2(p)$ and $\PSL_2(p)$, further examples of perfect groups in $\mathcal{P}$ are listed in Table \ref{tab_extension_counts}. The five smallest perfect groups that are not in $\mathcal{P}$ are $A_6$ and {\small\texttt{PerfectGroup}}$(n,k)$ for $(n,k)$ in $\{(504,1), (720,1), (960,1), (960,2)\}$.

Let $G$ be a non-solvable group with perfect residuum $P\in\mathcal{P}$ and let $t$ be as in Definition~\ref{def_classP}. As before, we  write $C=C_G(P)$ and $Z=Z(P)$, and denote by $\phi\colon G\to \Aut(P)$ the conjugation action. Then $A=\langle t\rangle$ is a supplement to $\Inn(P)$ and we define $S=\phi^{-1}(A)$ as the corresponding preimage supplement (see Definition \ref{def_preimage}), that is,
\[S=\{g\in G\mid \text{ conjugation by $g$ induces an element of $A$}\}.\]
Note that $A\cap\Inn(P)=1$ since $t=1$ or $t$ is an outer involution, so Proposition \ref{prop_nilp}b) is applicable.

\begin{lemma}\label{lem_S} With the previous notation, the following hold.
\begin{ithm}
\item The group $S$ is a solvable supplement to $P$ in $G$ with $C\leq S$, $S\cap P=Z$, and $|S|=|Z||G/P|$.
\item We have $Z\leq Z(G)$ and $[S:C]=[G:PC]\leq 2$. In particular, $C$ is normal in $S$, and $S/Z\cong G/P$.
\item If $t'\in\Aut(P)$ has the same properties as $t$ in Definition~\ref{def_classP}, then the preimage supplement defined by $\langle t'\rangle$ is $P$-conjugate to $S$.
\item If $G=PC$, then $S=C$. If $G\neq PC$, then there are elements $x\in G\setminus PC$ with $x^2\in C$, and for every such $x$ the group $\langle C,x\rangle$ is conjugate to $S$ under $P$.
\end{ithm}
\end{lemma}  
\begin{proof}   
\begin{iprf}
\item  This follows from Proposition~\ref{prop_nilp}b).
\item Since $Z\unlhd G$ has order at most $2$, it must be central. Part a) implies that $S\cap PC=C(S\cap P)=C$, and so $G/PC=SPC/PC\cong S/C$. By Lemma~\ref{lem_basic}a), this group embeds into $\Out(P)$, which has order at most $2$ since $P\in\mathcal{P}$; this implies that $C\unlhd S$. The  isomorphism $S/Z\cong G/P$ follows from a).
\item If $t=1$, then $\Out(P)=1$ and  $t'=1$, so the preimage supplement is $S=C$. If $t\ne 1$, then $t$ and $t'$ are outer involutions and $t'=\phi(x)^{-1}t\phi(x)$ for some $x\in P$ by Definition \ref{def_classP}. Now the claim follows from  $\phi^{-1}(\langle t'\rangle)=x^{-1}\phi^{-1}(A)x=S^x$.
\item If $G=PC$, then $S=C$ by b). Now let $G> PC$. Since $C=\ker\phi$, this implies that $\Inn(P)<\phi(G)$. Since $|\Out(P)|\leq 2$, this forces $\phi(G)=\Aut(P)$ and $t\ne 1$. Thus, $\phi(x)=t$ for some $x\in G\setminus PC$ with  $x^2\in C$. Conversely, if $x\in G\setminus PC$ with $x^2\in C$, then $t'=\phi(x)$ is an outer involution with $\Aut(P)=\langle\Inn(P),t'\rangle$. Clearly,  $\phi^{-1}(\langle t'\rangle)=\langle C,x\rangle$, and now the claim follows from c).\qedhere
\end{iprf}
\end{proof}

Motivated by these results, we define the following.
\begin{definition}\label{def_triple} 
\begin{ithm}
\item A \emph{supplement flag} is a triple $(S,C,Z)$ of groups such that $S$ is solvable, $C\leq S$ has index at most $2$, and $Z\leq Z(S)\cap C$ has order at most $2$.
\item An \emph{isomorphism} $(S_1,C_1,Z_1)\to(S_2,C_2,Z_2)$ of supplement flags is an isomorphism $\theta\colon S_1\to S_2$ with $\theta(C_1)=C_2$ and $\theta(Z_1)=Z_2$.
\end{ithm}
\end{definition}

\begin{lemma}\label{lem_flag}  Let $G$ be a non-solvable group with perfect residuum $P\in\mathcal{P}$ and let $\Aut(P)=\langle \Inn(P),t\rangle$ be as in Definition \ref{def_classP}. Let $S=\phi^{-1}(\langle t\rangle)$ be the preimage supplement defined by $t$. Then  $(S,C_G(P),Z(P))$ is a supplement flag, and its isomorphism type does not depend on the choice of $t$.
\end{lemma}
\begin{proof}
Let $C=C_G(P)$ and $Z=Z(P)$. Lemma~\ref{lem_S}a,b) shows that $S$ is solvable, $C\leq S$ with $[S:C]\leq 2$, and $Z\leq Z(G)$; moreover, $Z=P\cap C\leq C$ by Lemma~\ref{lem_basic}a), and $|Z|\leq 2$ since $P\in\mathcal{P}$. In conclusion, $Z\leq Z(S)\cap C$. If $t'$ is another choice for $t$, then Lemma~\ref{lem_S}c) shows that $\phi^{-1}(\langle t'\rangle)=S^x$ for some $x\in P$, and conjugation by $x$ is an isomorphism $(S,C,Z)\to(S^x,C,Z)$ since $C,Z\unlhd G$.
\end{proof} 
 
We call the flag in Lemma \ref{lem_flag}  the \emph{supplement flag of $G$}. 
 
\begin{theorem}\label{thm_main}
Let $G_1$ and $G_2$ be non-solvable groups with perfect residua $P_1,P_2\in\mathcal{P}$, and with supplement flags $(S_1,C_1,Z_1)$ and $(S_2,C_2,Z_2)$, respectively. Then
\[G_1\cong G_2\quad\Longleftrightarrow\quad P_1\cong P_2\ \text{ and }\ (S_1,C_1,Z_1)\cong(S_2,C_2,Z_2).\]
\end{theorem}
\begin{proof} 
  For $i\in\{1,2\}$ let $\Aut(P_i)=\langle \Inn(P_i),t_i\rangle$ as in Definition \ref{def_classP}. If $P_1\not\cong P_2$, then both sides of the equivalence are false, and there is nothing to show. Thus, suppose  $\pi'\colon P_1\to P_2$ is an isomorphism. By Definition~\ref{def_classP}, the automorphism $\pi'\circ t_1\circ \pi'^{-1}$ is conjugate to $t_2$ under $\Inn(P_2)$; replacing $\pi'$ by its composition with an inner automorphism of $P_2$, we can assume that $\pi'\circ t_1\circ \pi'^{-1}=t_2$. Let  $A_2=\langle t_2\rangle$ and $A_1=\pi'^{-1}\circ A_2\circ\pi'=\langle t_1\rangle$,  let $S_1$ and $S_2$ be the associated preimage supplements, and write $U_1=S_1\cap P_1=Z_1$ and $U_2=S_2\cap P_2=Z_2$, see  Lemma~\ref{lem_S}a). Proposition~\ref{prop_isosupp} now shows that $G_1\cong G_2$ if and only if there are $\beta\in A_2$ and an isomorphism $\sigma\colon S_1\to S_2$ such that $\pi=\beta\circ\pi'$ and $\sigma$ satisfy \eqref{eq_iso1}, \eqref{eq_iso2}, \eqref{eq_iso3}. Since $P_1\cong P_2$, it therefore remains to show that such $\beta$ and $\sigma$ exist if and only if $(S_1,C_1,Z_1)\cong(S_2,C_2,Z_2)$.
 
  First, let $\beta$ and $\sigma$ be as above. Then $\sigma(Z_1)=Z_2$ by \eqref{eq_iso1}, and \eqref{eq_iso3} shows that $\phi_2(\sigma(s))=1$ if and only if $\phi_1(s)=1$. Since $C_i=\ker\phi_i\leq S_i$, this means that $\sigma(C_1)=C_2$, so $\sigma$ is an isomorphism of supplement flags.

  Conversely, let $\sigma$ be an isomorphism of supplement flags. We show that \eqref{eq_iso1}, \eqref{eq_iso2}, \eqref{eq_iso3} hold for $\beta=1$ (so for $\pi=\pi'$). We have $\sigma(Z_1)=Z_2=\pi'(Z_1)$, which is \eqref{eq_iso1}, and \eqref{eq_iso2} follows since $|Z_1|\leq 2$. For \eqref{eq_iso3}, let $s\in S_1$. If $s\in C_1$, then $\sigma(s)\in C_2$, and both sides of \eqref{eq_iso3} are trivial. If $s\notin C_1$, then $\phi_1(s)=t_1$; since $\sigma(C_1)=C_2$, this implies that $\sigma(s)\in S_2\setminus C_2$, and so $\phi_2(\sigma(s))=t_2$. Since $t_2=\pi'\circ t_1\circ\pi'^{-1}$ by the choice of $\pi'$, we get $\phi_2(\sigma(s))=\pi'\circ\phi_1(s)\circ\pi'^{-1}$, as claimed. 
\end{proof} 
 
\begin{remark}\label{rem_nonconstisom} 
The proof of Theorem~\ref{thm_main} also yields an explicit isomorphism. Let $(S_i,C_i,Z_i)$ be the supplement flag of $G_i$ defined by $t_i$ as in Lemma~\ref{lem_flag}, let $\sigma\colon S_1\to S_2$ be an isomorphism of flags, and let $\pi\colon P_1\to P_2$ be an isomorphism with $\pi\circ t_1\circ\pi^{-1}=t_2$. We have seen in the proof that such $\pi$ exists whenever $P_1\cong P_2$. Then $\sigma$ and $\pi$ satisfy \eqref{eq_iso1}, \eqref{eq_iso2}, \eqref{eq_iso3}, and so $\psi\colon G_1\to G_2$, $sp\mapsto\sigma(s)\pi(p)$, is an isomorphism. We stress that \emph{no explicit isomorphism $P_1\to P_2$ is needed to decide whether $G_1\cong G_2$}:  it is sufficient to test whether $P_1\cong P_2$ (see Section~\ref{sec_perfectid}) and to compare the supplement flags.  
\end{remark}   
 
We conclude this section with a correspondence between isomorphism types of flags and of groups. 

\begin{theorem}\label{thm_class}
Fix $P\in\mathcal{P}$ and $m\geq 1$. Mapping a group to its supplement flag induces a bijection between the isomorphism types of groups $G$ with $G^{(\infty)}\cong P$ and $|G/G^{(\infty)}|=m$, and the isomorphism types of supplement flags $(S,C,Z)$ with $|Z|=|Z(P)|$ and $[S:C]\leq|\Out(P)|$ and $|S|=|Z|m$.
\end{theorem} 
\begin{proof}  
  Lemma~\ref{lem_S} shows that the supplement flag of $G$ has the required properties; Theorem~\ref{thm_main} shows that the map is injective. For surjectivity, we consider a supplement flag $(S,C,Z)$ as in the theorem and show that it comes from a suitable group $G$. Let $t$ be as in Definition~\ref{def_classP}. Recall that  $[S:C]\leq|\Out(P)|=|\langle t\rangle|\leq 2$, so $S/C$ embeds into $\langle t\rangle$. Thus, there is a homomorphism $\alpha\colon S\to\langle t\rangle$ with kernel $C$. Let $\iota\colon Z\to Z(P)$ be the unique isomorphism. Every automorphism of $P$ fixes $\iota(z)$ for all $z\in Z$. Since $Z\leq Z(S)\cap C$,  it follows that $N=\{(z,\iota(z)^{-1})\mid z\in Z\}$ is a central subgroup of $S\ltimes_\alpha P$, defined as in Proposition~\ref{prop_decomp}. We now define $G=(S\ltimes_\alpha P)/N$, and identify $S$ and $P$ with their images in $G$. Then $G=SP$ and $P\cap S=Z=Z(P)$, and $G/P\cong S/Z$ is solvable. Since $P$ is perfect, $P=G^{(\infty)}$. It remains to show that $S$ is the preimage supplement defined by $A=\langle t\rangle$. By construction, $s^{-1}ps=p^{\alpha(s)}$ for all $s\in S$ and $p\in P$, so $sp\in G$ induces $\alpha(s)\phi(p)$ on $P$. Since $\Inn(P)\cap A=1$, this lies in $A$ if and only if $p\in Z(P)$; since $Z=Z(P)$, this  holds if and only if $sp\in S$, and it is trivial if and only if $sp\in C$. Thus, $(S,C,Z)$ is the supplement flag of~$G$.   
\end{proof}

\begin{remark}\label{rem_cohom}
  Theorem~\ref{thm_class} is related to the cohomological description of extensions with non-abelian kernel. Let $V=G/P$, and let $\chi\colon V\to\Out(P)$ be the homomorphism induced by $\phi$. In the language of \cite[Section~11.1]{rob}, the map $\chi$ is the \emph{coupling} of $V$ to $P$. By \cite[(11.4.10)]{rob}, if $\chi$ is realised by some extension, then the equivalence classes of extensions of $V$ by $P$ with coupling $\chi$ correspond to the elements of $H^2(V,Z(P))$ where $Z(P)$ is a $V$-module via $\chi$. If $Z(P)=1$, then there is exactly one such class for each coupling, see \cite[(11.4.21)]{rob}. Now let $P\in\mathcal{P}$. Since $\Aut(P)\to\Out(P)$ maps $\langle t\rangle$ onto $\Out(P)$, every coupling $\chi$ lifts to a homomorphism $V\to\langle t\rangle\leq\Aut(P)$ and therefore is realised by a split extension. However, equivalence of extensions requires fixed identifications of the normal subgroup with $P$ and of the quotient with $V$, so different couplings and different elements of $H^2(V,Z(P))$ can yield isomorphic groups; the cohomological description often contains many isomorphic duplicates. In contrast, Theorem~\ref{thm_class} describes isomorphism types directly and does not require an explicit isomorphism between the perfect residua, see Remark~\ref{rem_nonconstisom}.
\end{remark}

\section{Fast identification of perfect groups}\label{sec_perfectid}
Our isomorphism test in Section~\ref{sec_test} requires the identification of perfect residua. The aim of this section is to introduce an algorithm for this task \rev{that applies to the orders covered by GAP's perfect group library}; our implementation is part of our GAP package {\small\tt NonsolvGrpIso} \cite{package}.

Before we do that, we recall a result of Herzog \cite{Herzog} that allows us to identify the groups $\PSL_2(p)$ and $\SL_2(p)$ by their orders; this is relevant because these groups lie in $\mathcal{P}$. 

\begin{proposition}[\!\!\cite{Herzog}]\label{prop_herzog}
Let $p>3$ be a prime and $P$ a perfect group. If $|P|=p(p^2-1)/2$, then $P\cong\PSL_2(p)$, and if $|P|=p(p^2-1)$, then $P\cong\SL_2(p)$.
\end{proposition}
\begin{proof}
In both cases, $|P|<p^3$, and the Sylow $p$-subgroups of $P$ have order $p$ and intersect pairwise trivially. Since $p>3$, it follows from \cite[Theorem~1]{Herzog} that $P\cong\PSL_2(p)$ or $P\cong\SL_2(p)$, or that $p>5$ is a Fermat prime and $P\cong\PSL_2(p-1)$. The last case cannot occur since for $p>5$ the order $|\PSL_2(p-1)|=p(p-1)(p-2)$ differs from $p(p^2-1)/2$ and from $p(p^2-1)$.
\end{proof} 


The perfect groups of order less than $2\cdot 10^6$ have been classified by Holt \& Plesken \cite{HoltPlesken} and Hulpke \cite{hulpke}, and are available in a library in GAP \cite{gap,PerfGrpManual}. What has been missing is an effective identification function: given a perfect group $P$ of order $n$, determine $k$ such that $P$ is isomorphic to the library group {\small\tt PerfectGroup}$(n,k)$; we call $[n,k]$ the ID of $P$. For groups that are not constructed from the library, the existing function {\small\tt PerfectIdentification} in GAP tests the candidates of order $n$ with {\small\tt IsomorphismGroups}, which is generally ineffective. Similar perfect groups can be hard to distinguish by invariants even for \emph{small} orders: for example, Hulpke \cite[Section~2.2]{hulpke} identified the Brauer pair {\small\tt PerfectGroup}$(61440,i)$ for $i\in\{37,38\}$  as an example where known invariants were not faster than the construction of an isomorphism. In general, there is a need for new fast invariants, and our implementation provides these.

\begin{remark}\label{rem_notcovered}
  \rev{In our runtime tests we apply the identification algorithm to a random conjugate of each library group, so that no precomputed data attached to the library group is used; the following timings were obtained on an Apple M4 with GAP 4.16.1.

 \vspace*{-1ex}   
    
\begin{iprf}
\item[$\bullet$] \emph{Fast identification.} Except for seven orders, every perfect group in the library is identified in under $0.5$s, with an average of $45$ms per group; in particular, this covers all perfect groups of order less than $245760$. For example, our method identifies each group of the Brauer pair discussed above in $0.3$s, whereas the generic {\small\tt PerfectIdentification} takes more than one minute.
\item[$\bullet$] \emph{Exceptional orders.} The seven exceptional orders are $2^i|\PSL_2(5)|$ for $12\le i\le 15$ and $2^i|\PSL_2(7)|$ for $11\le i\le 13$; these were already identified as bottlenecks in \cite{HoltPlesken,hulpke}; see also Section~\ref{sec_bottlenecks}. The following table provides the identification runtimes for six of these orders.
\begin{center}\small
\begin{tabular}{rclrrr}
\hline
\multicolumn{3}{c}{order} & groups & average & maximum\\
\hline
$245760$&=&$2^{12}|\PSL_2(5)|$ & $582$ & $318$ms & $1.4$s\\
$344064$&=&$2^{11}|\PSL_2(7)|$ & $291$ & $200$ms & $1.2$s\\
$491520$&=&$2^{13}|\PSL_2(5)|$ & $1004$ & $496$ms & $2.6$s\\
$688128$&=&$2^{12}|\PSL_2(7)|$ & $508$ & $268$ms & $1.3$s\\
$983040$&=&$2^{14}|\PSL_2(5)|$ & $1880$ & $538$ms & $3.7$s\\
$1376256$&=&$2^{13}|\PSL_2(7)|$ & $1639$ & $288$ms & $1.7$s\\
\hline
\end{tabular}
\end{center}
\item[$\bullet$] \emph{Work in progress.} The remaining exceptional order is $1966080=2^{15}|\PSL_2(5)|$, with $7344$ groups. For $50$ of these groups we have not yet found fast invariants and the algorithm resorts  to {\small\tt IsomorphismGroups}. Of the other groups, $5118$ are identified in under $1$s and $1355$ in $1$-$3$s, that is, $88.7\%$ of these groups can be identified in under $3$s each. The rest requires $3$-$10$s ($636$ groups), $10$-$60$s ($169$ groups), or $1$-$3$min ($16$ groups).
\end{iprf}}
\end{remark}

For each order $n$ with more than one library group, we use a decision tree that has been computed in advance from the library groups of order $n$. Each inner node of the tree names an isomorphism invariant and stores the different values of this invariant on the library groups below the node; there is one child for each value, and each leaf stores an ID. To identify $P$, we start at the root, evaluate the invariant of the current node on $P$, move to the child with the resulting value, and return the final leaf.  The invariants are usually cheap to compute and include element orders and properties of conjugacy classes of the groups and specific subgroups (Sylow subgroups, maximal subgroups, etc.). \rev{For many larger orders, an important strategy was to recurse and use our identification on certain  perfect sections of the group, such as the perfect residua of maximal subgroups or of their quotients by central involutions.} The trees are organised such that  expensive invariants are only evaluated for small sets of candidates; we refer to the manual of \cite{package} for more details.

\section{An isomorphism test for groups in $\mathcal{G}$}\label{sec_test}
We now turn Theorem~\ref{thm_main} into an isomorphism test and canonical labels for non-solvable groups in~$\mathcal{G}$.

\subsection{Isomorphism test} Algorithm~\ref{alg_test} takes as input two non-solvable groups; if the perfect residua cannot be identified or do not lie in $\mathcal{P}$, then it returns {\small\tt fail} (\emph{unsupported}), and otherwise it returns  whether the input groups are isomorphic or not. This test is non-constructive because it does not construct  an isomorphism between the input groups or between their  perfect residua; it does require, however, an isomorphism test for supplement flags, that is, for solvable groups, for which effective algorithms exist. We discuss the individual steps of the algorithm below. 
 
\begin{algorithm}[ht]
\caption{\textsc{IsIsomorphic}$(G_1,G_2)$}\label{alg_test}
\begin{algorithmic}[1]
\Require non-solvable groups $G_1$ and $G_2$
\Ensure {\small\tt true} if $G_1\cong G_2$;\; {\small\tt false} if $G_1\not\cong G_2$;\; {\small\tt fail} if some $G_i\notin\mathcal{G}$ or  $P_i$ cannot be identified
\IfThen{$|G_1|\neq|G_2|$}{\Return {\small\tt false}}
\State compute $P_i=G_i^{(\infty)}$ for $i=1,2$
\State identify $P_1$ and $P_2$\Comment{Section~\ref{sec_perfectid}}
\IfThen{$P_1$ or $P_2$ could not be identified or is not in $\mathcal{P}$}{\Return {\small\tt fail}}
\IfThen{$P_1\not\cong P_2$}{\Return {\small\tt false}} 
\State compute $C_i=C_{G_i}(P_i)$, $Z_i=Z(P_i)$, and $[G_i:P_iC_i]$ for $i=1,2$
\IfThen{$[G_1:P_1C_1]\neq[G_2:P_2C_2]$}{\Return {\small\tt false}}
\State compute the supplements $S_1$ and $S_2$\Comment{Lemma~\ref{lem_S}d)}
\State \Return whether $(S_1,C_1,Z_1)\cong(S_2,C_2,Z_2)$\Comment{Theorem \ref{thm_main}}
\end{algorithmic}
\end{algorithm}
\enlargethispage{0.5cm}
\begin{proposition}\label{prop_alg} 
If Algorithm~\ref{alg_test} returns {\small\tt true} or {\small\tt false}, then $G_1\cong G_2$ or $G_1\not\cong G_2$, respectively. 
\end{proposition}
\begin{proof}
By Lemma~\ref{lem_basic}, isomorphic groups have the same order, isomorphic perfect residua, and the same index $[G_i:P_iC_i]$, so the answers in Lines~1, 5, and~7 of Algorithm~\ref{alg_test} are correct. If Line~8 is reached, then $P_1\cong P_2$ and these groups lie in $\mathcal{P}$. By Lemma~\ref{lem_S}d), Line~8 yields the supplement flags of $G_1$ and $G_2$, so the answer in Line~9 is correct by Theorem~\ref{thm_main}.
\end{proof}

\noindent{\bf Computing the supplement.} Let $G$ be a group with perfect residuum $P\in\mathcal{P}$ and $C=C_G(P)$. We first test whether $G=PC$. If so, then $S=C$ by Lemma \ref{lem_S}d); otherwise, we have  $[G:PC]=2$ and, up to conjugacy,   $S=\langle C,x\rangle$ for any $x\in G\setminus PC$ with $x^2\in C$. Lemma~\ref{lem_flag} shows that the isomorphism type of the supplement flag does not depend on the choice of $x$. To find such $x$, we choose a random  $y\in G\setminus PC$, write $|y|=2^em$ with $m$ odd, and set $x=y^m$. Then $x\notin PC$ since $m$ is odd, and $x$ has the required property if and only if $x^2$ commutes with the generators of $P$. Since $\phi(G)=\Aut(P)$ and $\phi$ has fibres of equal size, $\phi(y)$ is uniformly distributed on $\Aut(P)\setminus\Inn(P)$. This coset contains the outer involution $t$, so each $y$ succeeds with positive probability. A deterministic approach is to find a suitable $x$ in a Sylow $2$-subgroup $Q$ of $G$: since $\phi(Q)$ is a Sylow $2$-subgroup of $\Aut(P)$, it contains a conjugate of an outer involution. Once $S$ is constructed we use standard computational group theory methods to compute  a polycyclic presentation of $S$ that exhibits $C$ and $Z$, see \cite[Chapter~8]{HoltEick}.

\smallskip

\noindent{\bf Isomorphism of supplement flags.} Let $(S_1,C_1,Z_1)$ and $(S_2,C_2,Z_2)$ be the supplement flags computed in our algorithm. Recall that $S_1$ and $S_2$ are solvable groups of order $|Z_i||G_i/P_i|$. The first step is to construct an isomorphism $\sigma\colon S_1\to S_2$; if $S_1$ and $S_2$ are groups of prime power order, this can be done with the algorithms of  \cite{Obrien93}; for general solvable groups this can be achieved with the algorithms in  \cite[Section~8.9]{HoltEick}. If no such isomorphism exists, then the flags are not isomorphic. Otherwise, $(S_1,C_1,Z_1)$ and $(S_2,C_2,Z_2)$ are isomorphic if and only if  $(\sigma(C_1),\sigma(Z_1))$ and $(C_2,Z_2)$ lie in the same orbit under the action of $\Aut(S_2)$ on pairs of subgroups: if $\theta$ is an isomorphism of supplement flags, then $\theta\circ\sigma^{-1}\in\Aut(S_2)$ maps $(\sigma(C_1),\sigma(Z_1))$ to $(C_2,Z_2)$; conversely, if $\alpha\in\Aut(S_2)$ maps $(\sigma(C_1),\sigma(Z_1))$ to $(C_2,Z_2)$, then $\alpha\circ\sigma$ is an isomorphism of supplement flags.

\smallskip

\noindent{\bf A constructive test.} Algorithm~\ref{alg_test} can be made constructive as follows, cf.\ Remark~\ref{rem_nonconstisom}. We run Lines 1 to 8 and return the result if there is one. Otherwise, we execute Line~9: this either returns {\small\tt false} or an isomorphism $\sigma\colon S_1\to S_2$ of supplement flags. In the latter case, we compute an isomorphism $\pi'\colon P_1\to P_2$, which exists by Line~5. This is a potential bottleneck, but for $\SL_2(p)$ and $\PSL_2(p)$ there exist effective isomorphism constructions that have been developed as part of the Matrix Group Recognition program, see \cite{recog}.  

If $G_1=P_1C_1$, then we set $\pi=\pi'$. If $G_1>P_1C_1$, then we choose $x\in S_1\setminus C_1$ and define  $\tau=\pi'\circ\phi_1(x)\circ\pi'^{-1}$. Since $\phi_i$ maps $S_i\setminus C_i$ to an outer involution of $P_i$ and $\sigma(x)\in S_2\setminus C_2$, both $\tau$ and $\phi_2(\sigma(x))$ are outer involutions of $P_2$. By Definition~\ref{def_classP}, they are conjugate under $\Inn(P_2)=\phi_2(P_2)$, hence there is $g\in G_2$ with $\phi_2(g\sigma(x)g^{-1})=\tau$.  The proof of Lemma~\ref{lem_S}d) shows that $\phi_2(G_2)=\Aut(P_2)$, so finding $g$ is a conjugacy problem in $\Aut(P_2)$. (This is another potential bottleneck.) Now define  $\pi\colon P_1\to P_2$ by $\pi(p)=\pi'(p)^g$.

Lastly, write $h\in G_1$ as $h=sp$ with $s\in S_1$ and $p\in P_1$, and define $\psi\colon G_1\to G_2$, $sp\mapsto\sigma(s)\pi(p)$.  \enlargethispage{0.4cm}

\begin{lemma}\label{lem_constr}
With the previous notation, $\psi\colon G_1\to G_2$ is an isomorphism.
\end{lemma}
\begin{proof} 
  By Lemma~\ref{lem_S}, each  $U_i=S_i\cap P_i=Z_i$. By Proposition~\ref{prop_isopair}, it suffices to show that $\sigma$ and $\pi$ satisfy \eqref{eq_iso1}, \eqref{eq_iso2}, \eqref{eq_iso3}. Note that $\sigma(Z_1)=Z_2$ since  $\sigma$ is an isomorphism of supplement flags, so \eqref{eq_iso1} holds. Since $\pi\colon P_1\to P_2$ is an isomorphism,  $\pi(Z_1)=\pi(Z(P_1))=Z(P_2)=Z_2$, which implies $\sigma|_{Z_1}=\pi|_{Z_1}$ since $|Z_1|\leq 2$; thus \eqref{eq_iso2} holds. The elements $s\in S_1$ satisfying \eqref{eq_iso3} form a subgroup of $S_1$ that contains $C_1$: if $s\in C_1$, then $\sigma(s)\in C_2$, so both sides of \eqref{eq_iso3} are trivial. If $G_1=P_1C_1$, then $S_1=C_1$ by Lemma~\ref{lem_S}, and \eqref{eq_iso3} holds. If $G_1>P_1C_1$, then $[S_1:C_1]=[G_1:P_1C_1]=2$ by Lemma~\ref{lem_S}, so $S_1=\langle C_1,x\rangle$, and it remains to prove that \eqref{eq_iso3} holds for $x$. This follows by construction of $g$, $\tau$, and $\pi$:  for all $p\in P_1$ we have $\pi(p^x)=\pi'(p^x)^g=\tau(\pi'(p))^g=\pi'(p)^{g\sigma(x)}=\pi(p)^{\sigma(x)}$.
\end{proof}

\subsection{Canonical labels} A \emph{canonical labelling} of a class of groups assigns to each group a label such that two groups are isomorphic if and only if they have the same label. With such a labelling, a list of $m$ groups can be reduced up to isomorphism by checking equality of labels, instead of performing up to $m(m-1)/2$ isomorphism tests. In \cite{BADH}, a canonical labelling is described for solvable groups: given a solvable group $S$, the algorithm constructs an isomorphism $S\to\can(S)$ onto a group $\can(S)$ that is given by a canonical polycyclic presentation, such that two solvable groups $S$ and $T$ are isomorphic if and only if $\can(S)$ and $\can(T)$ are defined by the \emph{same} presentation. For the subclass of $p$-groups, a canonical presentation is defined in \cite{Obrien93}. Theorem~\ref{thm_main} allows us to define a canonical labelling for non-solvable groups with perfect residuum in $\mathcal{P}$. For this we fix a total ordering on the set of pairs of subgroups of $\can(S)$, for example, by considering the normal forms of induced polycyclic generating sets; cf.\ \cite{Obrien93}. We also need a canonical label $\ell(P)$ for $P\in\mathcal{P}$; this could be the ID of $P$ (Section \ref{sec_perfectid}) or the order of $P$ (if Proposition \ref{prop_herzog} applies).  
 
\begin{theorem}\label{thm_label}
Let $G$ be a non-solvable group with perfect residuum $P\in\mathcal{P}$ and supplement flag $(S,C,Z)$, and let $\gamma\colon S\to\can(S)$ be an isomorphism onto the canonical presentation of $S$. Let $(C',Z')$ be the minimal element of the orbit of $(\gamma(C),\gamma(Z))$ under $\Aut(\can(S))$, and suppose $P$ has a canonical label $\ell(P)$. Then $(\ell(P),\can(S),C',Z')$  is a canonical label for $G$.
\end{theorem} 
\begin{proof}
Let $G_1$ and $G_2$ be two such groups with the data as in the theorem. If $G_1\cong G_2$, then $P_1\cong P_2$, so $\ell(P_1)=\ell(P_2)$, and Theorem~\ref{thm_main} yields an isomorphism $\theta\colon S_1\to S_2$ of supplement flags. Thus, $\can(S_1)=\can(S_2)$, and $\gamma_2\circ\theta\circ\gamma_1^{-1}$ is an automorphism of this group that maps $(\gamma_1(C_1),\gamma_1(Z_1))$ to $(\gamma_2(C_2),\gamma_2(Z_2))$, so both pairs have the same minimal orbit element.  Conversely, if the labels agree, then $P_1\cong P_2$ and $\can(S_1)=\can(S_2)$, and there are $\alpha_1,\alpha_2\in\Aut(\can(S_1))$ with $\alpha_i(\gamma_i(C_i))=C'$ and $\alpha_i(\gamma_i(Z_i))=Z'$. Now  $\gamma_2^{-1}\circ\alpha_2^{-1}\circ\alpha_1\circ\gamma_1$ is an isomorphism of supplement flags, and  the claim follows from Theorem~\ref{thm_main}.
\end{proof}

\section{Implementation and examples}\label{sec_experiments}
We have implemented our (non-)constructive isomorphism test for groups in $\mathcal{G}$ in the GAP package {\small\tt NonsolvGrpIso} \cite{package}; this package also contains our implementation of the perfect group identification discussed in Section \ref{sec_perfectid}. All experiments below have been carried out on an Apple M4 with 32GB RAM, and runtimes are reported in seconds; we used GAP 4.16.1 and {\sc Magma} V2.29-4.  Our final implementation has been refactored, improved, and tested with the LLM Claude Pro. 

The strategy of our algorithm is to shift the difficulty of isomorphism testing of non-solvable groups to the identification of perfect residua and the construction of isomorphisms for solvable supplement flags. The practicality of our isomorphism tests therefore depends on how well we can compute with the solvable  groups. The latter can still be challenging, for example, for large $p$-groups.  We start in Section \ref{sec_3840new} with a classification of the groups of order $3840$ with perfect residuum $\SL_2(5)$, see Section~\ref{sec_issues}. The speed-up provided by our algorithms is also demonstrated in Section \ref{sec_ex23040}, where we consider some groups of order $23040$. We conclude with Section~\ref{sec_ex30720} where we construct bottleneck cases: some groups of order $30720$ where the solvable supplement is a $2$-group of order $2^9$. We compare our GAP implementation against the existing functionality in GAP, and we  also compare a few examples with {\sc Magma}'s implementation of  \cite{cannon}, which works with the solvable radical paradigm.

\subsection{Groups of order $3840$ with residuum $\SL_2(5)$}\label{sec_3840new}
We reconsider the groups $G$ of order $3840=32\cdot|\SL_2(5)|$ with perfect residuum  $\SL_2(5)$, see Section~\ref{sec_bottlenecks}. Each such group is an extension of a group of order $1920$ with perfect residuum  $\SL_2(5)$ by a group of order $2$. By the SmallGroups Library, there are $381$ groups of order $1920$ with perfect residuum isomorphic to $\SL_2(5)$. For each of these, we use {\small\texttt{CyclicExtensions}} from the GrpConst package to compute all extensions by a cyclic group of order $2$; unlike {\small\texttt{UpwardsExtensions}}, this does not reduce the extensions up to isomorphism. In total, this took about $7$mins and resulted in $35164$ groups of order $3840$, between $8$ and $592$ for each group of order $1920$. By construction, every group of order $3840$ with perfect residuum isomorphic to $\SL_2(5)$ is isomorphic to at least one of these $35164$ groups, and it remains to reduce this list up to isomorphism. For each group $G$ we first computed the following flag invariant, where $P=G^{(\infty)}$ and $(S,C,Z)$ denotes the supplement flag:
\[ 
  \kappa(G)=\big([G:PC],\ (\texttt{\small IdSmallGroup}(H) :  H\in\{S,\;C,\;S/Z,\;C/Z\})\big);
\]
note that only groups with the same invariant need to be tested for isomorphism. Computing $\kappa(G)$ for all $35164$ groups took about $3$mins and partitioned them into $3490$ clusters with at most $59$ groups per cluster. Within each cluster, we used our non-constructive isomorphism test to compare each group with the representatives of the isomorphism types found so far; this took about $10$mins for $33810$ tests, that is, about $18$ms per test. Up to isomorphism, we determined exactly $3675$ groups of order $3840$ with perfect residuum isomorphic to $\SL_2(5)$; this agrees with the number in Table~\ref{tab_counts}, which was derived independently from \cite{thesis,HornCounts}. We note that the invariant $\kappa(G)$ almost separates the isomorphism types: $3329$ of the $3490$ clusters consist of a single isomorphism type, and no cluster contains more than $4$ isomorphism types ($141$, $16$, and $4$ clusters contain $2$, $3$, and $4$ types, respectively). On average a cluster contains about $10$ groups but only $1.05$ isomorphism types. Our computations did not require more than $500$MB of memory.    

Recall from Section~\ref{sec_bottlenecks} that {\small\texttt{UpwardsExtensions}} could not complete this computation: on the same machine, it also computed the extensions of order $3840$ with {\small\texttt{CyclicExtensions}}, within about $7$mins, but then, while reducing them up to isomorphism (with invariants, randomised tests, and GAP's {\small\texttt{IsomorphismGroups}}), it exceeded a memory limit of $30$GB after about $20$mins. On a server with $512$GB of memory, it computed the extensions of order $3840$ in about $11$mins, but then did not finish the isomorphism reduction within $12$ hours (by which time it used about $187$GB of memory). In contrast, Theorem~\ref{thm_class} yields this classification directly, without constructing any group of order $3840$: the isomorphism types correspond to the isomorphism types of supplement flags $(S,C,Z)$ with $|S|=64$, $[S:C]\leq 2$, and $|Z|=2$. Thus, for each of the $267$ groups $S$ of order $64$, it suffices to determine the $\Aut(S)$-orbits on pairs $(C,Z)$, where $C=S$ or $[S:C]=2$, and $Z\leq Z(S)\cap C$ has order~$2$. This takes about $3$s and again yields $3675$ isomorphism types ($649$ with $G=PC$ and $3026$ with $[G:PC]=2$). Our computation with the $35164$ groups above is therefore not the fastest way to classify these groups, but it demonstrates our isomorphism test on the kind of list produced by iterated cyclic extensions.  We refer to \cite{3840} for an independent construction of all the $5120$ non-solvable groups of order $3840$ for the  \emph{L-functions and modular forms database} (LMFDB) project.

\subsection{Some extensions of order 23040}\label{sec_ex23040}
We consider groups $G_1,\ldots,G_6$ of order $23040$ with perfect residuum isomorphic to $\SL_2(5)$. We write $P_i=G_i^{(\infty)}$, $C_i=C_{G_i}(P_i)$, and $Z_i=Z(P_i)$, and denote by $(S_i,C_i,Z_i)$ the supplement flag. Each flag satisfies $|S_i|=384$, $|C_i|=192$, and $|Z_i|=2$, and the isomorphism types of $S_i$, $C_i$, and $G_i/P_i$ are listed  in Table~\ref{tab:groups23040}.  We use our non-constructive and constructive isomorphism tests, GAP's {\small\texttt{IsomorphismGroups}}, and {\sc Magma}'s {\small\texttt{IsIsomorphic}} to confirm that these groups are pairwise non-isomorphic; we also test isomorphism of each $G_i$ with a random conjugate of $G_i$. The runtimes of these tests are reported in Table~\ref{tab:runtimes23040}; each listed time is the mean of five runs, and in each run $G_j$ was replaced by a random conjugate. Our isomorphism tests took at most $0.06$s per pair, while {\small\texttt{IsomorphismGroups}} took between $3.4$s and $6.7$s for non-isomorphic pairs and between $36$s and $89$s for isomorphic pairs.  {\sc Magma}'s {\small\texttt{IsIsomorphic}} is comparable to our tests for non-isomorphic pairs (at most $0.01$s), except for the test $G_2\cong G_6$, which took $36$s. For isomorphic pairs it took between $0.10$s and $19$s, the slowest cases being $G_2$ and $G_6$ with $19$s and $14$s, respectively. {\sc Magma} uses the algorithm of \cite{cannon} for constructing isomorphisms and presumably relies on invariants for an initial non-isomorphism test; it seems the latter are not able to quickly distinguish $G_2$ and $G_6$, which would explain the longer runtime for this pair. 

\begin{table}[h]
  \centering\small
  \caption{GAP's {\small\texttt{IdSmallGroup}} for  $S_i$, $C_i$, and $G_i/P_i$}
  \label{tab:groups23040}
  \begin{tabular}{crrrrl}
    \toprule 
    $i$ & $S_i$ & $C_i$ & $G_i/P_i$ & degree of $G_i$ \\
    \midrule
    1 & $(384, 2857)$  & $(192, 848)$  & $(192, 515)$  & $203$ \\  
    2 & $(384, 8497)$  & $(192, 233)$  & $(192, 1171)$ & $111$ \\
    3 & $(384, 12856)$ & $(192, 759)$  & $(192, 1149)$ & $323$ \\
    4 & $(384, 16552)$ & $(192, 1463)$ & $(192, 1361)$ & $325$ \\
    5 & $(384, 1726)$  & $(192, 104)$  & $(192, 302)$  & $195$ \\
    6 & $(384, 9671)$  & $(192, 507)$  & $(192, 1180)$ & $115$ \\
    \bottomrule
  \end{tabular}
\end{table} 

\begin{table}[h]
  \centering\small
  \caption{Order $23{,}040$ runtimes for testing $G_i\cong G_j$. Each entry
    $\begin{smallmatrix}a & b\\ c & d\end{smallmatrix}$ gives the runtimes $a,b,c,d$ of our non-constructive test,  constructive test, GAP's
    {\small\texttt{IsomorphismGroups}},  and {\sc Magma}'s {\small\texttt{IsIsomorphic}}, respectively}
  \label{tab:runtimes23040}
  \begin{tabular}{@{}c*{6}{@{\hspace{1em}}r@{\hspace{.5em}}r}@{}}
    \toprule
    $i\;\backslash\; j$
      & \multicolumn{2}{@{\hspace{1em}}c}{1} & \multicolumn{2}{@{\hspace{1em}}c}{2}
      & \multicolumn{2}{@{\hspace{1em}}c}{3} & \multicolumn{2}{@{\hspace{1em}}c}{4}
      & \multicolumn{2}{@{\hspace{1em}}c}{5} & \multicolumn{2}{@{\hspace{1em}}c@{}}{6} \\
    \midrule
    \multirow{2}{*}{1}
      & 0.03 & 0.03 & 0.01 & 0.02 & 0.02 & 0.02 & 0.02 & 0.02 & 0.01 & 0.01 & 0.01 & 0.01 \\
      & 88.76 & 0.21 & 3.51 & 0.00 & 5.30 & 0.00 & 5.02 & 0.00 & 4.38 & 0.00 & 3.41 & 0.00 \\\hline
    \multirow{2}{*}{2}
      & & & 0.03 & 0.03 & 0.02 & 0.02 & 0.02 & 0.02 & 0.01 & 0.01 & 0.01 & 0.01 \\
      & & & 72.45 & 19.03 & 5.73 & 0.00 & 5.57 & 0.00 & 4.68 & 0.00 & 3.87 & 36.00 \\\hline
    \multirow{2}{*}{3}
      & & & & & 0.06 & 0.04 & 0.02 & 0.02 & 0.02 & 0.02 & 0.02 & 0.03 \\
      & & & & & 63.36 & 0.47 & 6.66 & 0.00 & 6.01 & 0.00 & 5.14 & 0.00 \\\hline
    \multirow{2}{*}{4}
      & & & & & & & 0.03 & 0.04 & 0.02 & 0.02 & 0.02 & 0.02 \\
      & & & & & & & 69.99 & 0.17 & 5.79 & 0.00 & 4.91 & 0.00 \\\hline
    \multirow{2}{*}{5}
      & & & & & & & & & 0.03 & 0.04 & 0.01 & 0.01 \\
      & & & & & & & & & 36.34 & 0.10 & 4.73 & 0.00 \\\hline
    \multirow{2}{*}{6}
      & & & & & & & & & & & 0.03 & 0.03 \\
      & & & & & & & & & & & 37.39 & 14.18 \\
    \bottomrule
  \end{tabular}
\end{table}

\begin{table}[ht] 
  \centering\small
  \caption{GAP's {\small\texttt{IdSmallGroup}} for $S_i$, $C_i$, $C_i/Z_i$, and $H_i/P_i$}
  \label{tab:groups30720}
  \begin{tabular}{crrrr}
    \toprule
    $i$ & $S_i$ & $C_i$ & $C_i/Z_i$ & $H_i/P_i$ \\
    \midrule
    1 & $(512, 10476779)$ & $(256, 49833)$ & $(128, 2300)$ & $(256, 55968)$ \\
    2 & $(512, 10476872)$ & $(256, 51551)$ & $(128, 2295)$ & $(256, 55967)$ \\
    3 & $(512, 10477010)$ & $(256, 51483)$ & $(128, 2295)$ & $(256, 55967)$ \\
    4 & $(512, 10481128)$ & $(256, 51556)$ & $(128, 2297)$ & $(256, 55967)$ \\
    5 & $(512, 10481221)$ & $(256, 46352)$ & $(128, 2287)$ & $(256, 55968)$ \\
    6 & $(512, 10481182)$ & $(256, 49833)$ & $(128, 2296)$ & $(256, 55968)$ \\
    \bottomrule
  \end{tabular}
\end{table}

\subsection{Constructing a bottleneck example}\label{sec_ex30720}
We consider groups $H_1,\ldots,H_6$ of order $30720$ with perfect residuum  $\SL_2(5)$, each given as a degree $6144$ permutation group; we use the notation of Section~\ref{sec_ex23040}: each supplement flag satisfies $|S_i|=512$, $|C_i|=256$, and $|Z_i|=2$, and $[H_i:P_iC_i]=2$; the isomorphism types of $S_i$, $C_i$, $C_i/Z_i$, and $H_i/P_i$ are listed in Table~\ref{tab:groups30720}, where we use \cite{512} for the {\small\texttt{IdSmallGroup}} functionality. Each $S_i$ is a $2$-group with $Z(S_i)=S_i'=\Phi(S_i)\cong C_2^3$ and $S_i/\Phi(S_i)\cong C_2^6$.  We chose the $S_i$ among the groups of order $2^9$ for which the enumeration of supplement flags was time-consuming when the number of groups of order $30720$ in Table~\ref{tab_counts} was determined. We proceed as in the example of Section \ref{sec_ex23040} and report runtimes in Table \ref{tab:runtimes30720}. Our algorithms for $H_i\cong H_j$ with $i\ne j$ are fast since the supplement flags are easily distinguished. All four tests for $H_i\cong H_i$ are omitted since each of these either timed out after $30$mins or reached a $24$GB memory limit.  For our algorithms, the bottleneck is the computation with the supplement groups; this illustrates the limitation for large $p$-groups mentioned above. For all other tests $H_i\cong H_j$ with $i\ne j$, we used a time out limit of $15$mins; {\sc Magma}'s {\small\texttt{IsIsomorphic}} did not finish within  that time  for any pair.

\begin{table}[ht]
  \centering\small
  \caption{Order $30{,}720$ runtimes  for testing $H_i\cong H_j$ with $i<j$, using the format as in Table \ref{tab:runtimes23040}; the
    time out (T) was set to $15$mins} 
  \label{tab:runtimes30720}
  \begin{tabular}{@{}c*{5}{@{\hspace{1em}}r@{\hspace{.5em}}r}@{}}
    \toprule
   $i\;\backslash\; j$
      & \multicolumn{2}{@{\hspace{1em}}c}{2}
      & \multicolumn{2}{@{\hspace{1em}}c}{3}
      & \multicolumn{2}{@{\hspace{1em}}c}{4}
      & \multicolumn{2}{@{\hspace{1em}}c}{5}
      & \multicolumn{2}{@{\hspace{1em}}c@{}}{6} \\
    \midrule
    \multirow{2}{*}{1}
      & 0.16 & 0.16 & 0.15 & 0.14 & 0.16 & 0.16 & 0.15 & 0.15 & 0.16 & 0.16 \\
      & 496.19 & T & 488.59 & T & 493.77 & T & 347.69 & T & 491.57 & T \\\hline
    \multirow{2}{*}{2}
      & & & 0.16 & 0.16 & 0.16 & 0.16 & 0.16 & 0.16 & 0.15 & 0.15 \\
      & & & 499.23 & T & 493.30 & T & 355.84 & T & 486.05 & T \\\hline
    \multirow{2}{*}{3}
      & & & & & 0.17 & 0.16 & 0.15 & 0.15 & 0.17 & 0.17 \\
      & & & & & 495.53 & T & 370.69 & T & 498.77 & T \\\hline
    \multirow{2}{*}{4}
      & & & & & & & 0.15 & 0.15 & 0.16 & 0.16 \\
      & & & & & & & 355.53 & T & 484.54 & T \\\hline
    \multirow{2}{*}{5}
      & & & & & & & & & 0.16 & 0.16 \\
      & & & & & & & & & 356.58 & T \\
    \bottomrule\\[0.3cm]
  \end{tabular}
\end{table}

\appendix
\section{Extension counts for perfect groups in $\mathcal{P}$}

Table \ref{tab_counts} lists the number of non-solvable groups of order  $60\cdot 2^k$ for $k=4,\ldots,9$ and their perfect residuum $P$; these counts illustrate that the majority of non-solvable groups of these orders have a residuum isomorphic to $\PSL_2(5)\cong A_5$ or $\SL_2(5)$. These counts were derived from \cite{thesis,HornCounts}.

Table~\ref{tab_extension_counts} counts the number of isomorphism types of $G\in\mathcal{G}$ of order less than $23{,}040$ and lists the isomorphism types of the corresponding perfect residua $P\in\mathcal{P}$.  The entries sum to $8{,}618{,}989$ out of the $8{,}626{,}860$ non-solvable groups in this order range; the extension counts are derived from \cite{thesis}. 

\begin{table}[ht]
\centering\small
\caption{Non-solvable groups $G$ of order $60\cdot 2^k$ for $k=4,\ldots,9$ and $P=G^{(\infty)}$}
\label{tab_counts} 
\begin{tabular}{@{}rrrrrr@{}}\toprule
order & no.\ non-solvable $G$ & $P\cong \PSL_2(5)$ & $P\cong \SL_2(5)$ & other $P$& share of $\PSL_2(5)$, $\SL_2(5)$\\\midrule
$960$ & $107$ & $42$ & $63$ & $2$ & $98.13\%$\\
$1920$ & $588$ & $195$ & $381$ & $12$ & $97.96\%$\\
$3840$ & $5{,}120$ & $1{,}387$  & $3{,}675$ & $58$  & $98.87\%$\\
$7680$ & $99{,}926$ & $19{,}324$ & $80{,}318$  & $284$ & $99.72\%$\\
$15{,}360$ & $8{,}279{,}717$ & $1{,}083{,}472$  & $7{,}194{,}454$ & $1{,}791$ & $99.98\%$\\
$30{,}720$ & $4{,}733{,}622{,}392$ & $408{,}526{,}597$ &  $4{,}325{,}079{,}472$& $16{,}323$ & $>99.99\%$\\\bottomrule\\[0.3cm]
\end{tabular}
\end{table}

 {\small
\begin{table}[ht]
  \centering
   \caption{Proportion of groups in $\mathcal{G}$ among non-solvable groups of order $<23{,}040$}
\label{tab_extension_counts} 
\small
\begin{tabular}{@{}p{0.62\textwidth}rcr@{}}
\toprule
residuum & no.\ of groups  & & proportion \\
\midrule
$\PSL_2(5)$ & $1{,}143{,}744$ & \multirow{5}{*}{$\left.\begin{array}{c}\vphantom{a}\\\vphantom{a}\\\vphantom{a}\\\vphantom{a}\\\vphantom{a}\end{array}\right\}$} & \multirow{5}{*}{$99.9004\%$} \\
$\SL_2(5)$ & $7{,}361{,}926$ & & \\
$\PSL_2(7)$ & $23{,}731$ & & \\
$\SL_2(7)$ & $87{,}943$ & & \\
 $\SL_2(11)$ and $\PSL_2(11)$ & $926$ & & \\
\midrule
other $\SL_2(p)$, $p\in\{13,17,19,23\}$ & $130$ & \multirow{2}{*}{$\left.\begin{array}{c}\vphantom{a}\\\vphantom{a}\end{array}\right\}$} & \multirow{2}{*}{$0.0034\%$} \\
other $\PSL_2(p)$, $p\in\{13,17,19,23,29,31\}$ & $163$ & & \\   
\midrule
$M_{11}$ & $2$ & \multirow{5}{*}{$\left.\begin{array}{c}\vphantom{a}\\\vphantom{a}\\\vphantom{a}\\\vphantom{a}\\\vphantom{a}\end{array}\right\}$} & \multirow{5}{*}{$0.0049\%$} \\
$\texttt{PerfectGroup}(1344,k)$, $k\in\{1,2\}$ & $184$ & & \\
$\texttt{PerfectGroup}(2688,k)$, $k\in\{1,2,3\}$ & $223$ & & \\
$\texttt{PerfectGroup}(n,k)$\\ with $(n,k)\in\{(5616,1),(6048,1),(11520,4),(21504,9),$\newline\hspace*{2.1cm}$(21504,13),(21504,20),(21504,21)\}$ & $17$ & & \\
\midrule
no.\ groups  of order $<23{,}040$ with residuum in $\mathcal{P}$  & $8{,}618{,}989$ & & $99.9088\%$ \\
no.\ non-solvable groups  of order $<23{,}040$ with residuum outside $\mathcal{P}$ & $7{,}871$ & & $0.0912\%$ \\
total no.\ non-solvable groups of order $<23{,}040$ & $8{,}626{,}860$ & & $100.0000\%$ \\
\bottomrule
\end{tabular}
\end{table}
}

\enlargethispage{1cm}


\begin{thebibliography}{99}
\bibitem{HornCounts}
M.\ Horn. Numbers of isomorphism types of finite groups of given order.
See \httpsurl{groups.quendi.de/}; the new version \httpsurl{groupcounts.org/} is still under development and not yet publicly available.
\end{thebibliography}
\end{document}